\documentclass[12pt,a4paper,reqno]{amsart}
\usepackage[T2A]{fontenc}

\usepackage{hyphenat}

\usepackage[english]{babel}

\usepackage{xcolor}
\usepackage{hyperref}

\usepackage{amsmath, amssymb, amsthm, mathtools, thmtools, mathdots, graphicx}

\makeatletter
\renewcommand\thmt@autorefsetup{%
  \@xa\def\csname\thmt@envname autorefname\@xa\endcsname\@xa{\thmt@thmname}%
}
\makeatother

\usepackage{tikz}
\usepackage{multicol}
\usepackage[shortlabels]{enumitem}

\definecolor{linkcolor}{HTML}{970505}
\definecolor{urlcolor}{HTML}{799B03} 
\definecolor{citecolor}{HTML}{799B03}

\hypersetup{pdfstartview=FitH,  linkcolor=linkcolor,urlcolor=urlcolor, citecolor = citecolor,  colorlinks=true }

\DeclareMathOperator{\Vol}{Vol}

\DeclareMathOperator{\grad}{grad}

\usepackage{graphicx}
\usepackage[all]{xy}
\usepackage[left=3cm,right=3cm,top=3cm,bottom=3cm,bindingoffset=0cm]{geometry}
1

\usepackage{subfig}

\theoremstyle{definition}
\newtheorem{theorem}{Theorem}[section]
\newtheorem{proposition}[theorem]{Proposition}
\newtheorem{lemma}[theorem]{Lemma}

\theoremstyle{definition}

\newtheorem{remark}[theorem]{Remark}

\theoremstyle{definition}

\usepackage{import}
\usepackage{xifthen}
\usepackage{pdfpages}
\usepackage{transparent}

\begin{document}

\title{On  monotonicity-like results for Neumann eigenvalues}

\author[1]{Aleksei Kislitsyn}
\address{Department of Higher Geometry and Topology, Faculty
of Mathematics and Mechanics, Moscow State University, Leninskie Gory,
GSP-1, 119991, Moscow, Russia}
\address{Independent University of Moscow, Bolshoy
Vlasyevskiy Pereulok 11, 119002, Moscow, Russia}
\email{aleksei.kislitcyn@math.msu.ru, aleksk2001@yandex.ru}

\begin{abstract}
    We prove an inequality between the Neumann eigenvalues of a planar Euclidean domain and a quadratic polynomial of the Neumann eigenvalues of its subdomain. The coefficients of this polynomial depend on the Neumann Cheeger constant, the radius of a tubular neighborhood of the subdomain and the difference between the volumes of the domains. We also prove a lower bound for the Neumann eigenvalues of a domain with a smooth boundary.

\end{abstract}

\maketitle

\section{Introduction}

Let $\Omega \subset \mathbb{R}^2$ be a Euclidean domain with smooth boundary. Consider the Dirichlet  (\ref{pr1}) and the Neumann (\ref{pr2}) eigenvalue problems for the Laplace operator,

\noindent\begin{minipage}{.5\linewidth}
 \begin{equation}
    \label{pr1}
 \begin{cases}
   -\Delta u = \lambda^D u,
   \\
   u|_{\partial \Omega} = 0,
\end{cases}
\end{equation}
\end{minipage}%
\begin{minipage}{.5\linewidth}
 \begin{equation}
    \label{pr2}
 \begin{cases}
   -\Delta u = \lambda^N u,
   \\
   \frac{\partial u}{\partial \nu}|_{\partial \Omega} = 0.
\end{cases}
\end{equation}
\end{minipage}
It is well known that these problems have discrete spectrum 
$$0 < \lambda_1^D(\Omega) \leqslant \lambda_2^D(\Omega) \leqslant ... \leqslant \lambda_k^D(\Omega) \leqslant ...,$$
 $$0 = \lambda_1^N(\Omega) \leqslant \lambda_2^N(\Omega) \leqslant ... \leqslant \lambda_k^N(\Omega) \leqslant ...,$$ 
 see e. g. \cite{LMP}. 

The classic monotonicity result for the Dirichlet Laplacian states that for $\Omega \subset \Omega'$ we have $\lambda_k^D(\Omega') \leqslant \lambda_k^D(\Omega)$, see e. g. \cite[Theorem 3.2.1]{LMP}. Moreover, there is a strict domain monotonicity property in this case, see e. g. \cite[Proposition 3.2.2]{LMP} and \cite{MMP}. Strict domain monotonicity means that $\lambda_k^D(\Omega') < \lambda_k^D(\Omega)$ if $\Omega' \setminus \Omega$ contains an nonempty open set.

But these results do not hold for the Neumann Laplacian. One can consider a thin rectangle inscribed along a diagonal of the square (see e. g.  \cite[\S 10]{laugesen2012spectraltheorypartialdifferential} for details). In the case of convex domains Funano proved monotonicity up to a constant factor.

\begin{theorem}[\cite{funano2023notedomainmonotonicityneumann}]
There exists a universal constant $C > 0$ such that for
any two bounded {\em convex} domains $\Omega \subset \Omega'$ in $\mathbb{R}^n$ with piecewise smooth boundaries the eigenvalues of their Neumann eigenvalues satisfy the inequality
\begin{equation}
\label{fun_ineq}    
\lambda_k^N(\Omega') \leqslant C n^2 \lambda_k^N(\Omega).
\end{equation}
The constant can be chosen as $C = (92)^2$.
\end{theorem}
Recently, some estimates for constant $C$ were achieved in \cite{freitas2025domainmonotonicityneumanneigenvalues}. 

In this paper we study monotonicity in a non-convex case. As it was noted in \cite{funano2023notedomainmonotonicityneumann}, there is no universal constant $C$ such that (\ref{fun_ineq}) holds for every pair of not necessarily convex domains. In this paper we prove a non-linear with respect to $\lambda_k^N(\Omega)$ inequality for $\lambda_k^N(\Omega')$. Suppose that $\partial \Omega$ is an embedded submanifold. Then one can construct a normal tubular neighborhood of $\partial \Omega$.  Let $\delta_0(\Omega)$ be the radius of the maximal normal tubular neighborhood of $\partial \Omega$, more details are provided in Section~\ref{aux}. We denote by $h_N(\Omega)$ the Neumann Cheeger constant of the domain $\Omega$, see e.g. \cite[\S 5.2]{LMP} for more details. 

\begin{theorem}
\label{main_col}
Let $\Omega \subset \Omega'$ be planar bounded Euclidean domains such that $\partial \Omega$ is a smooth embedded submanifold and $\partial \Omega'$ is Lipschitz. Then there exists a real constant $C_1$ such that
     $$\lambda_k^N(\Omega') \leqslant \lambda_k^N(\Omega) +  C_1^2
     \Big( 1+ \frac{  1}{\delta^2_0(\Omega)  h^2_N(\Omega)} \Big)^2 (\lambda^N_k(\Omega))^2 \Vol(\Omega' \setminus \Omega),$$
     where the constant can be chosen as $C_1 = 702$.
\end{theorem}

Let us note that unlike Funano inequality, ours is not linear with respect to $\lambda_k^N(\Omega)$, but it is applicable in non-convex case. We provide a proof of  Theorem \ref{main_col} in Section \ref{sec_main_col}. In fact we prove a more general theorem, see Theorem \ref{main_est}, and obtain  Theorem \ref{main_col} as a corollary. Recently some quadratic inequalities for eigenvalues were obtained in \cite{hu2025multipleeigenvalueswidth, hu2026quadraticcomparisonneumanneigenvalues}.

Now we apply Theorem \ref{main_col} in order to obtain lower bounds for Neumann eigenvalues. Let us note that estimates for the Neumann eigenvalues only in terms of the diameter of a domain are impossible in general case. One can consider  dumbbell domains, see \cite{MR117419} for more details. However, in the special case of convex domains  it was proved in \cite{MR117419} that $\lambda_2^N(\Omega) > \pi^2 D^{-2}(\Omega)$, where  we denote the diameter of a domain by $D(\Omega)$. Later Li and Yau proved in \cite{MR573435} that for compact Riemannian manifolds with non-negative Ricci curvature and convex boundary one has
$$\lambda^N_k(M) \geqslant C(n) \frac{k^{2/n}}{D(M)}.$$
Here $C(n)$ is some constant that depends only on the dimension of a manifold, and $D(M)$ denotes the diameter of the manifold. The condition of convex boundary means that the second fundamental form of the boundary is not negatively-defined, see e.g.  \cite{MR2928240} for details. Recently, more estimates were obtained in the case when Ricci curvature is bounded by some positive constant from below, see \cite{MR2928240}.

In a non-convex case there is a Cheeger inequality for the second eigenvalue, 
$$\lambda^N_2(\Omega) \geqslant \frac{1}{4} h^2_N(\Omega),$$
see e. g. \cite{LMP}. To the best of the author knowledge there are no other known non-trivial estimates in this case. In the following theorem we provide such an estimate.  

\begin{theorem}
\label{ch_like}
    Let $\Omega$ be a planar bounded Euclidean domain such that $\partial \/ \Omega$ is a smooth embedded submanifold. Then
\begin{equation}
\label{ch_like_in}
\lambda_k(\Omega) \geqslant \frac{\sqrt{k} -1}{18} \left( \frac{\delta^2_0(\Omega) h_N^2(\Omega)}{ C_1 D(\Omega) \left(1 + \delta^2_0(\Omega) h_N^2(\Omega) \right)} \right)^2,
\end{equation}
    where the constant can be chosen as $C_1 = 702$.
\end{theorem}

Note that this estimate has worse asymptotic with respect to $k$ than the inequality that was proved by Li and Yau, but our estimate  is still valid in the non-convex case. Also, according to the Weyl’s law, see e. g. \cite[\S 3.3]{LMP},  the optimal asymptotic for lower bound is of order $k$ but not $\sqrt{k}$ as in (\ref{ch_like_in}).

\section{Auxiliary statements}
\label{aux}

Let $\Omega \subset \mathbb{R}^2$ be a bounded domain such that $\partial \Omega$ is a smooth embedded submanifold of $\mathbb{R}^2$. We denote the unit inward normal vector to $\partial\Omega$ at point $p$ by $n(p)$. Also we denote the oriented curvature of $\partial \Omega$ at point $p$ by $k(p)$.  Note that $\partial \Omega$ is compact, so we define $K = \max\limits_{p\in \partial\Omega} |k(p)|$. Let us construct a normal tube for $\partial \Omega$. This is a standart construction from differential topology, see \cite{MR1336822}, but we will outline it in order to introduce some notation. 
 
 For any $\delta \geqslant 0$ consider a map $$r_\delta: \partial \Omega \times (-\delta, \delta) \to \mathbb{R}^2, \,\,r(p, t) = p + t n(p).$$  
Denote the image of $r_\delta$ by $A_\delta$. Arguing as in \cite[Proposition 3]{MR3837152} one can show that there exists $\delta > 0$ such that $r_{\delta}$ is a diffeomorphism on its image. Let $ \delta_0(\Omega)$ be the supremum over all $\delta$, such that $r_\delta$ is a diffeomorphism. Note that $r_{\delta_0(\Omega)}$ is also a diffeomorphism. We will call $\delta_0(\Omega)$ the \textit{radius of the maximal normal tube} of $\partial \Omega$.

\begin{remark}
\label{delta_leq_K}
Let us remark  that $\delta_0(\Omega) \leqslant \frac{1}{K}$. Take $p \in \partial \Omega$ such that $|k(p)| = K$. Consider a case $k(p) = K$.  Let $\gamma$ be a connected component of $\partial \Omega$ that contains $p$. Suppose that $s$ is a natural parameter on $\gamma$. Then by the Frenet formulas 
$$\frac{\partial r_{\delta_0(\Omega)}}{\partial s} \Big( p, \frac{1}{K} \Big ) = \dot{\gamma} - \frac{K}{K} \dot{\gamma} =0. $$ 
So, if $\delta_0(\Omega) > K$ then $r_{\delta_0(\Omega)}$ is not a local diffeomorphism. One can consider the case $k(p) =- K$ in a simular way.
\end{remark}

In order to obtain eigenvalue inequalities we need the gradient estimates from \cite{MR4172683}. For any $\delta \in (0, \delta_0)$   define a function $f_\delta : \Omega \cup A_{\delta}  \to \mathbb{R}$ in a following way,

$$
f_\delta(x)=
\begin{cases}
\frac{1}{3 \delta^3} t^3 - \frac{1}{\delta^2} t^2+ \frac{1}{\delta} t + 1, \, \text{if} \, x \in A_{\delta} \,\,\text{and} \, \, t < \delta,\\
4/3, \, \, \text{else}.
\end{cases}
$$
For a positive function $g \in C^2(\overline{\Omega})$ define a constant  
$$C(g) = \sup_\Omega \{2 |\grad \log g |^2 - \Delta \log g\}.$$
\begin{remark}
    In \cite{MR4172683}  this constant was denoted by $K(g)$. Also in \cite{MR4172683} a more general case  was consider. Namely, the case of Riemannian manifolds. So, in the definition of  $C(g)$ it was taken into account that Ricci curvature of $\Omega$ is equal to zero.
\end{remark}

\begin{lemma}
\label{lem_f_est}
    For every $\delta \in (0, \delta_0(\Omega))$ the following statements hold, (1) $f_\delta \in C^2(\overline{\Omega})$, (2) $\inf_\Omega f_\delta = 1$, (3) $||f||_{L_\infty(\Omega)} = \frac{4}{3}$, (4) $n \log f_\delta|_{\partial \Omega} \geqslant K$. For $\delta = \frac{4}{5} \delta_0(\Omega)$ we have  $C(f_\delta) \leq \frac{125}{8 \delta_0^2(\Omega)} $.

    \begin{proof}
         Let $\delta_0 = \delta_0(\Omega)$. It is clear that $f_\delta \in C^{\infty}(A_{\delta}), \, f_\delta \in  C^{\infty}(\Omega \setminus \overline{A_{\delta}})$. So, we only need to check that  $f_\delta \in C^2(\{r_{\delta}(p, \delta) : p \in \partial \Omega \})$. Let $s$ be a natural parameter on $\partial \Omega$ in the neighborhood of $p$. Consider local coordinates $(s, t)$.   A straightforward calculations show that 
        $$\lim_{t \to \delta -0} f_\delta(s, t) = \frac{4}{3}, \, \, \lim_{t \to \delta -0} \frac{ \partial f_\delta}{\partial t}(s, t)= \lim_{t \to \delta} \frac{1}{ \delta^3} t^2 - \frac{2}{\delta^2} t+ \frac{1}{\delta} = 0, $$
        $$\lim_{t \to \delta -0}  \frac{ \partial^2 f_\delta}{\partial t^2}(s, t)= \lim_{t \to \delta} \frac{2}{ \delta^3} t - \frac{2}{\delta^2}  = 0, \, \,   \frac{ \partial f_\delta}{\partial s}(s, t) \equiv 0.$$
        Hence, $f_\delta \in C^2(\overline{\Omega})$ and we have proved the first statement.

        Let us notice that $ \frac{ \partial f_\delta}{\partial t} \geqslant 0$ and $ f(s, 0) = 1$. So, the function $f$ is non-decreasing in $t$. Hence $\inf \limits_{\Omega} f_\delta = 1$ and $||f||_{L_\infty(\Omega)} = \frac{4}{3}$. So, we have proved (2) and (3).

        Note that $r_t = n$, so $n \log f_\delta|_{\partial \Omega} = \frac{\partial}{\partial t} \log f_\delta(s, 0) = \frac{1}{\delta}$. From Remark \ref{delta_leq_K} we get that $\delta < \delta_0(\Omega) \leqslant \frac{1}{K}$. Hence $n \log f_\delta|_{\partial \Omega} > K$, so we have obtained (4).

        Let us estimate $C(f_\delta)$. The function $f_\delta$ is constant on the set $\Omega \setminus \overline{A_{\delta}}$, hence, 
       $$ \sup_\Omega \{2 |\grad \log f_\delta |^2 - \Delta \log f_\delta\} = \sup_{A_{\delta}} \{2 |\grad \log f_\delta |^2 - \Delta \log f_\delta\}.$$

Fix a point $x \in A_\delta$, then $x = r_{\delta_0}(p, t)$ for some $p \in \partial \Omega$ and $t \in (0, \delta)$. Let $s$ be a natural parameter on $\partial \Omega$ in the neighborhood of $p$. Consider local coordinates $(s, t)$. It is easy to compute that in basis $\frac{\partial r_{\delta_0}}{\partial s}, \frac{\partial r_{\delta_0} }{\partial t}$ the matrix of standard Eucledian metric is given by
    \[
	\left(\begin{array}{@{}cccc@{}}
		(1 - t k)^2 &  0\\
		0 & 1
		\end{array}\right).
	\]
The following computations are done at the point $x \in A_\delta$ in local coordinates $(s, t)$.  Using that $f_\delta \geqslant 1$ we get
$$|\grad \log f_\delta|^2 = \left( \frac{\partial f_\delta}{\partial s} \frac{1}{(1 - t k) f_\delta} \right)^2 + \left( \frac{\partial f_\delta}{\partial t} \frac{1}{ f_\delta} \right)^2 \leqslant \left( \frac{\partial f_\delta}{\partial t}  \right)^2 \leqslant \frac{1}{\delta^2}.$$
Now let us estimate $|\Delta \log f_\delta |$. We have

$$|\Delta \log f_\delta | = \Big| \frac{1}{1 - t k } \frac{\partial}{\partial t} \big( (1 - t k )\frac{\partial \log f_\delta}{\partial t} \big) \Big| = $$

$$= \Big|- \frac{k}{(1 - t k) f_\delta} \frac{\partial f_\delta}{\partial t} + \frac{1}{f_\delta} \frac{\partial^2 f_\delta}{\partial  t^2} - \frac{1}{f^2_\delta} \big( \frac{\partial f_\delta}{\partial t} \big)^2 \Big|.$$
From the explicit expressions for $f_\delta$ and its derivative it is easy to see that $1 \leqslant |f_\delta| \leqslant \frac{4}{3}$, $|\frac{\partial f_\delta}{\partial t}| \leqslant \frac{1}{\delta}$, $|\frac{\partial^2 f_\delta}{\partial t^2}| \leqslant \frac{2}{\delta^2}$. So, we obtain 
$$|\Delta \log f_\delta | \leqslant \big|\frac{k}{1- t k} \big| \frac{1}{\delta} + \frac{2}{\delta^2} + \frac{1}{\delta^2}. $$

Using $t <\delta< \delta_0, \, |k| < K$ and $K < \frac{1}{\delta}$ we obtain the following inequality,

$$|\Delta \log f_\delta |\leqslant  \frac{3}{\delta^2} + \frac{1}{1 - \delta K} \frac{1}{ \delta^2}.$$

So,  $C(f) \leqslant  \frac{5}{\delta^2} + \frac{1}{1 - \delta K} \frac{1}{ \delta^2} $. By taking $\delta = \frac{4}{5} \delta_0(\Omega)$ and using $K \delta_0(\Omega) \leqslant 1$, we get
$$C(f)  \leqslant \frac{125}{8 \delta_0( \Omega)}.$$

    \end{proof}
\end{lemma}

\begin{proposition}
\label{prop_l2_linf}
    Let $\Omega$ be a bounded domain and let $\partial \Omega$ be a smooth embedded submanifold. Let $u_i$ be an eigenfucntion of  problem (\ref{pr2}) that corresponds to an eigenvalue $\lambda_i^N(\Omega)$. Then 
    $$||u_i||_{L^\infty(\Omega)} \leq 2 \Big(\frac{2 \pi}{3} - \frac{\sqrt{3}}{2} \Big )^{-\frac{1}{2}} \sqrt{ \frac{128 e}{9 \pi}\Big(\lambda^N_i(\Omega) + \frac{125}{8\delta_0^2(\Omega)} \Big )} ||u_i||_{L^2(\Omega)}.$$

\begin{proof}
    Put $\delta_0 = \delta_0 (\Omega)$ and $\lambda_i = \lambda^N_i (\Omega)$. Let $x_0$ be a point of global maximum of the function $|u_i|$. Without loss of generality we can assume that $u_i(x_0) = ||u_i||_{L^\infty(\Omega)}$. Also let 
    $$\varepsilon =\Big[\frac{128 e}{9\pi} \Big( \lambda_i +\frac{125}{8 \delta_0^2} \Big) \Big]^{-\frac{1}{2}}.$$
Note that $\varepsilon < \delta_0$. Let us consider two cases. 
     
     Firstly, the case when $x_0 \notin A_{\varepsilon}$. Let us show that $\text{dist}(x_0, \partial \Omega) \geqslant \varepsilon$. Suppose that $\text{dist}(x_0, \partial \Omega)  < \varepsilon$. Take a point $y \in \partial \Omega$ such that $\text{dist}(x_0, y) = \text{dist}(x_0, \partial \Omega)$. Note that $y$ is a critical point of the distance function, hence, the interval $(x_0, y)$ is orthogonal to $\partial \Omega$ at the point $y$. But then $x_0 = r_{\delta_0}(y,  \text{dist}(x_0, \partial \Omega)) $, so $x_0 \in A_{\varepsilon}$. This is a contradiction. Hence, $\text{dist}(x_0, \partial \Omega) \geqslant \varepsilon$ and $B_{\varepsilon}(x_0) \subset \Omega$.

    Let us estimate $||u_i||_{L^2(\Omega)}$ in this case.  We apply Lemma \ref{lem_f_est} and \cite[Theorem 1.2]{MR4172683} and obtain 
    \begin{equation}
    \label{est_ATW}
  ||\grad u_i||_{L^\infty(\Omega)} \leqslant  \sqrt{\frac{32 e}{9\pi} \Big( \lambda_i +\frac{125}{8 \delta_0^2} \Big) } || u_i||_{L^\infty(\Omega)}.
    \end{equation}
    Then we use the fact that for $x \in B_\varepsilon(x_0)$ one has
    \begin{equation}
    \label{est_grad_st}
        |u_i(x) - u_i(x_0)| \leqslant  ||\grad u_i||_{L^\infty(\Omega)} \, \text{dist}(x, x_0). 
    \end{equation}
Hence, $|u_i(x) - u_i(x_0)| \leqslant  \frac{1}{2}|| u_i||_{L^\infty(\Omega)}$ and $u_i(x) \geqslant \frac{1}{2}|| u_i||_{L^\infty(\Omega)} $ for $x \in B_\varepsilon(x_0)$. So,
$$||u||_{L^2(\Omega)} \geqslant ||u||_{L^2(B_\varepsilon(x_0))} \geqslant  \frac{\varepsilon \sqrt{\pi}}{2}|| u_i||_{L^\infty(\Omega)} = \Big[\frac{512 e}{9 \pi^2} \Big( \lambda_i +\frac{125}{8 \delta_0^2} \Big) \Big]^{-\frac{1}{2}}|| u_i||_{L^\infty(\Omega)}.$$
Therefore, we complete the proof in this case.

    Now let us consider the case when $x_0 \in A_{\varepsilon}$. Then $x_0 = r_{\delta_0}(p, d)$ for some $p \in \partial \Omega$ and $d \in (0, \varepsilon)$. Consider a point $q = r_{\delta_0}(p, \varepsilon)$. Let us show that $\text{dist}(q, \partial \Omega) \geqslant \varepsilon$. Suppose that $\text{dist}(q, \partial \Omega)  < \varepsilon$. Then there exists  a point $y \in \partial \Omega$ such that $\text{dist}(q, y) = \text{dist}(q, \partial \Omega)$. Arguing as in the previous case we conclude that $q = r_{\delta_0}(y, \ \text{dist}(q, \partial \Omega)) $. But $(y,  \text{dist}(q, \partial \Omega)) \neq (p, \varepsilon)$, so we arrive at a contradiction with fact that $r_{\delta_0}$ is a diffeomorphism.   Hence, $\text{dist}(q, \partial \Omega) \geqslant \varepsilon$ and $B_{\varepsilon}(q) \subset \Omega$. Therefore, $B_{\varepsilon}(q) \cap B_\varepsilon(x_0) \subset \Omega$.

    Now we estimate $||u_i||_{L^2(\Omega)}$ in the second  case. Note that $\text{dist}(q, x_0) \leqslant \varepsilon$, hence it is easy to check that $\text{Vol}(B_{\varepsilon}(q) \cap B_\varepsilon(x_0)) \geqslant (\frac{2 \pi}{3} - \frac{\sqrt{3}}{2}) \varepsilon^2$. In this case we also have estimates (\ref{est_ATW}) and (\ref{est_grad_st}) for $x \in B_{\varepsilon}(q) \cap B_\varepsilon(x_0)$. Hence, in $ B_{\varepsilon}(q) \cap B_\varepsilon(x_0)$ we have $u_i(x) \geqslant \frac{1}{2}|| u_i||_{L^\infty(\Omega)} $. So, 
    $$||u||_{L^2(\Omega)} \geqslant ||u||_{L^2( B_{\varepsilon}(q) \cap B_\varepsilon(x_0))} \geqslant   \frac{\varepsilon}{2}\sqrt{\frac{2 \pi}{3} -\frac{\sqrt{3}}{2}}  ||  u_i||_{L^\infty(\Omega)}.$$
    After substituting $\varepsilon$ we obtain the required estimate. 
\end{proof}
\end{proposition}

\begin{lemma}
\label{lemma_from_sq}
    Let $\Omega'' = [0, R]^2$ for some real number $R>0$. Then 
    \begin{equation}
    \label{sq_ineq}
        \lambda_k^N(\Omega'') \geqslant \frac{\pi (k-1)}{2 R^2}
    \end{equation}
    for $k \in \mathbb{N}$.
\begin{proof}

    Indeed, after rescaling the square we can assume that $R=1$. Then we apply \cite[Lemma 2.1]{MR3556370} and obtain
        $$\lambda_k^N(\Omega'') \geqslant 4 \pi (k-1) - 16 \sqrt{\pi (k-1)}.$$
        It is easy to check that $4 \pi (k-1) - 16 \sqrt{\pi (k-1)} > \frac{\pi (k-1)}{2} $ for $k \geqslant 8$. For $k < 8$  inequality (\ref{sq_ineq}) holds by direct computation of the eigenvalues. 
  \end{proof}  
\end{lemma}

\section{Proof of the main results}

Firstly, we state and prove a more general estimate than it is required in Theorem~\ref{main_col}.

\begin{theorem}
\label{main_est}
   Let $\Omega \subset \Omega'$ be planar bounded Euclidean domains such that $\partial \Omega$ is a smooth embedded submanifold and $\partial \Omega'$ is Lipschitz. Then  
$$\lambda^N_k(\Omega') \leqslant \lambda^N_k(\Omega) + C_0 \Big(\lambda^N_k(\Omega) + \frac{125}{8\delta_0^2(\Omega)} \Big )\Big(\frac{32 e}{9\pi} \Big( \lambda^N_k(\Omega) +\frac{125}{8 \delta_0^2(\Omega)} \Big) +  \frac{1}{\delta_0^2(\Omega)} \Big) \Vol (\Omega' \setminus \Omega),$$
where  constant $C_0$ can be chosen as 
$$C_0 = \Big(\frac{2 \pi}{3} - \frac{\sqrt{3}}{2} \Big )^{-1} \frac{512 e}{9 \pi }.$$
\end{theorem}

\begin{proof}

        Let $\delta_0 = \delta_0(\Omega), \, \lambda_i = \lambda_i^N(\Omega) , \, \lambda'_i = \lambda_i^N(\Omega')$ and let $u_1,\, ...., \,u_k$ be Neumann eigenfunctions  that correspond to eigenvalues $\lambda_1, \, ..., \, \lambda_k$. We assume that these eigenfunctions are $L_2(\Omega)$ orthonormal. Fix $\delta \in (0, \delta_0)$. Let us recall that  every $x \in A_{\delta_0}$  can be described as $x = r_{\delta_0}(p, t)$, where $p \in \partial \Omega$ and $t \in (-\delta_0, \delta_0)$. Now we extend the functions $u_1,\, ...., \,u_k$ into $\Omega'$ in a following way,

        \[
        u'_i(x) =
        \begin{cases}

        u_i(x) \text{ if } x\in \Omega, \\
         (1+\frac{t}{\delta})u_i(p, 0)  \text{ if } x \in A_{\delta} \setminus \Omega \, \text{ and } \, x = r_{\delta_0}(p, t), \\

         0,  \text{ else}. 
        \end{cases}
        \]
        Note that $u_i'$ are continuous functions. 

        Let us estimate $||\grad u'_i||_{L_\infty(\Omega' \setminus \Omega)}$. Note that $ ||\grad u'_i||_{L_\infty(\Omega' \setminus \Omega)} = ||\grad u'_i||_{L_\infty(A_{\delta} \setminus \Omega)}$. Now we consider an arbitrary  point $x \in A_{\delta} \setminus \Omega$. There exist $p \in \partial \Omega$ and $t \in (-\delta, 0)$ such that $x = r_{\delta_0}(p, t)$. Suppose that $\gamma$ is a connected component of $\partial \Omega$ such that $p \in \gamma$. Let $s$ be a natural parameter on $\gamma$. Then $(s, t)$ are local coordinates in a neighborhood of $x$. A straightforward computation shows that for $x \in A_{\delta} \setminus \Omega$ we have
        $$|\grad u'_i(x)|^2= \frac{(1 + \frac{t}{\delta})^2}{(1 - t k(s))^2} \Big( \frac{\partial u}{\partial s}(s, 0) \Big)^2 + \frac{u^2(s, 0)}{\delta^2} . $$
        Using  Remark \ref{delta_leq_K} one can show that 
        $$\frac{(1 + \frac{t}{\delta})^2}{(1 - t k(s))^2} \leqslant 1.$$
        Then,
        $$|\grad u'_i(x)|^2 \leqslant \Big( \frac{\partial u}{\partial s}(s, 0) \Big)^2 + \frac{u^2(s, 0)}{\delta^2}.$$
        Note that in basis $\frac{\partial r_{\delta_0}}{\partial s}, \frac{\partial r_{\delta_0}}{\partial t}$ the first coordinate of $\grad u_i$ is equal to $\frac{1}{(1- tk(s))^2}\frac{\partial u_i}{\partial s}$. So, one can easily check that $\frac{\partial u_i}{\partial s} (s, 0) \leqslant ||\grad u_i||_{L^\infty(\Omega)}$
        Hence,
        $$|\grad u'_i(x)|^2 \leqslant ||\grad u_i||^2_{L^\infty(\Omega)} + \frac{1}{\delta^2}||u_i||^2_{L^\infty(\Omega)}.$$
        It follows that $u_i' \in H^1(A_{\delta} \setminus \overline{\Omega})$. It is clear that $u_i' \in H^1(\Omega)$. We recall that $u_i'$ are continuous and using e.g. \cite[\S 2]{MR2402577} we conclude that $u_i' \in H^1(\Omega \cup A_{\delta} )$. Also note that  $u_i' \in H^1_0(\Omega \cup A_{\delta} )$. Let $\Omega''$ be an open ball such that $\Omega \cup A_{\delta} \subset \Omega''$ and $\Omega' \subset \Omega''$. We extend $u_i'$ by $0$ into $\Omega''$ and denote it also by $u_i'$. It is clear that $u_i' \in H^1_0(\Omega'')$. Hence,
        $u_i'|_{\Omega'} \in H^1(\Omega')$.
        
        Now we can estimate the norm of the gradient with help of the Lemma \ref{lem_f_est} and \cite[Theorem 1.2]{MR4172683}, so we  have  (\ref{est_ATW}) again. Hence,
        \begin{equation}
        \label{est_grad_u'}
|\grad u'_i(x)|^2 \leqslant \Big(\frac{32 e}{9\pi} \Big( \lambda_i +\frac{125}{8 \delta_0^2} \Big) +  \frac{1}{\delta^2} \Big)||u_i||^2_{L_\infty(\Omega)}.
        \end{equation}
        This holds for any point $x \in \Omega' \setminus \Omega$, so we obtained an estimate for 
        $||\grad u'_i||_{L_\infty(\Omega' \setminus \Omega)}$.

        Now we are ready to estimate $\lambda_k'$ with help of the variational principles (see e.g. \cite[Theorem 3.1.2]{LMP}). Consider  $L = \text{Span} \{u_1', \, ... ,\, u_k'  \} \subset H^1(\Omega')$. Then 
        $$\lambda'_k \leqslant \max_{v \in L \setminus \{ 0\}} \frac{||\grad v||^2_{L_2(\Omega')}}{|| v||^2_{L_2(\Omega')}}.$$
        Without loss of generality we can assume  that $v = \sum\limits_{i = 1}^k c_i u'_i$, where  $\sum\limits_{i = 1}^k c_i^2 = 1$. Then, 
        $$\lambda'_k \leqslant  \frac{||\grad v||^2_{L_2(\Omega)}}{|| v||^2_{L_2(\Omega)}} + \frac{||\grad v||^2_{L_2(\Omega' \setminus \Omega)}}{|| v||^2_{L_2(\Omega)}} \leqslant \lambda_k + ||\grad v||^2_{L_2(\Omega' \setminus \Omega)}.$$
        Here the last inequality holds due to variational principles and the choice of normalization of $u_i$ in $L_2(\Omega)$. Then 
        $$ ||\grad v||^2_{L_2(\Omega' \setminus \Omega)} \leqslant ||\grad v||^2_{L_\infty(\Omega' \setminus \Omega)} \text{Vol}(\Omega' \setminus \Omega) \leqslant \sum_{i = 1}^k||c_i\grad u'_i||^2_{L_\infty(\Omega' \setminus \Omega)} \text{Vol}(\Omega' \setminus \Omega). $$
       We apply (\ref{est_grad_u'}), use $\sum\limits_{i = 1}^k c_i^2 = 1$, and obtain that
       $$||\grad v||^2_{L_2(\Omega' \setminus \Omega)} \leqslant  \max_{i=1,..k} \Big(\frac{32 e}{9\pi} \Big( \lambda_i +\frac{125}{8 \delta_0^2} \Big) +  \frac{1}{\delta^2} \Big) \text{Vol}(\Omega' \setminus \Omega) ||u_i||^2_{L_\infty(\Omega)}.$$
Finally, we apply Proposition \ref{prop_l2_linf} and get

$$\lambda_k' \leqslant \lambda_k + \max_{i=1,..,k} \Big(\frac{2 \pi}{3} - \frac{\sqrt{3}}{2} \Big )^{-1} \frac{512 e}{9 \pi }\Big(\lambda_k + \frac{125}{8\delta_0^2} \Big )\Big(\frac{32 e}{9\pi} \Big( \lambda_k +\frac{125}{8 \delta_0^2} \Big) +  \frac{1}{\delta^2} \Big) \text{Vol}(\Omega' \setminus \Omega).$$
This inequality holds for every $\delta \in (0, \delta_0)$, hence, we obtain 
$$\lambda_k' \leqslant \lambda_k + \Big(\frac{2 \pi}{3} - \frac{\sqrt{3}}{2} \Big )^{-1} \frac{512 e}{9 \pi }\Big(\lambda_k + \frac{125}{8\delta_0^2} \Big )\Big(\frac{32 e}{9\pi} \Big( \lambda_k +\frac{125}{8 \delta_0^2} \Big) +  \frac{1}{\delta_0^2} \Big) \text{Vol}(\Omega' \setminus \Omega).$$
       
    \end{proof}

\subsection{Proof of  Theorem \ref{main_col}}
\label{sec_main_col}
\begin{proof}

Let $\delta_0 = \delta_0(\Omega), \, \lambda_i = \lambda_i^N(\Omega) , \, \lambda'_i = \lambda_i^N(\Omega')$.     This inequality clearly holds for $k = 1$. Let us check it for $k > 1$. It follows from Neumann Cheeger’s inequality (see e. g. \cite[Theorem 5.2.5]{LMP}) that

$$ \lambda_2^N(\Omega) \geqslant \frac{1}{4} h_N^2(\Omega).$$

Let $h_N = h_N(\Omega)$. It follows from  Theorem \ref{main_est}, Neumann Cheeger’s inequality  and the fact that for $i \leqslant j$ we have $\lambda_i^N(\Omega) \leqslant \lambda_j^N(\Omega) $ that
$$\lambda_k' \leqslant \lambda_k+ \Big(\frac{2 \pi}{3} - \frac{\sqrt{3}}{2} \Big )^{-1} \frac{512 e}{9 \pi }\Big(1 + \frac{125}{2 \delta_0^2 h_N^2} \Big )\Big(\frac{32 e}{9\pi} \Big( 1 +\frac{125}{ 2\delta_0^2 h_N^2} \Big) +  \frac{4}{\delta_0^2 h_N^2} \Big) \lambda_k^2 \text{Vol}(\Omega' \setminus \Omega) .$$
Taking $C_1 = 702$, we obtain 
     $$\lambda_k(\Omega') \leqslant \lambda_k(\Omega) + C_1^2 \Big( 1+ \frac{  1}{\delta^2_0(\Omega)  h^2_N(\Omega)} \Big)^2 \lambda^2_k(\Omega) \Vol(\Omega' \setminus \Omega).$$

\end{proof}

\subsection{Proof of  Theorem \ref{ch_like}}
\begin{proof}
    The diameter  of $\Omega$ is equal to $D(\Omega)$, hence, there exists a square $\Omega'$ with the  side of $2 D(\Omega)$ such that $\Omega \subset \Omega'$. Let $\Omega''$ be a square with side $3 D(\Omega)$ such that $\Omega' \subset \Omega''$. Note that $ 5 D^2(\Omega)\leqslant \Vol(\Omega'' \setminus \Omega) \leqslant 9 D^2(\Omega)$.
    Now we apply Theorem \ref{main_col} to domains $\Omega \subset \Omega''$ and obtain 
    $$\lambda_k(\Omega'') \leqslant \lambda_k(\Omega) + C_1^2 \Big( 1+ \frac{  1}{\delta^2_0(\Omega)  h^2_N(\Omega)} \Big)^2 \lambda^2_k(\Omega) \Vol(\Omega'' \setminus \Omega).$$

Now we apply  Lemma \ref{lemma_from_sq} and obtain
    $$\frac{\pi (k-1)}{18 D(\Omega)^2} \leqslant \lambda_k(\Omega) + C_1^2 \Big( 1+ \frac{  1}{\delta^2_0(\Omega)  h^2_N(\Omega)} \Big)^2 \lambda^2_k(\Omega) \Vol(\Omega'' \setminus \Omega).$$
    Note that this is a quadratic inequality with respect to $\lambda_k(\Omega)$. We solve it and using $\lambda_k(\Omega) \geqslant 0$ we obtain

  $$\lambda_k(\Omega) \geqslant \left(-1 + \sqrt{1 + 4 \frac{\pi (k-1)}{18 D(\Omega)^2}  A \Vol(\Omega'' \setminus \Omega)}  \right) \frac{1}{2 A \Vol(\Omega'' \setminus \Omega)},$$
  where 
  $$A = C_1^2 \Big( 1+ \frac{  1}{\delta^2_0(\Omega)  h^2_N(\Omega)} \Big)^2  .$$
  Then using the inequalities for $\Vol(\Omega'' \setminus \Omega)$ and a fact that $A > 1$ one can obtain 
  $$\lambda_k(\Omega) \geqslant \frac{\sqrt{k} -1}{18 D^2(\Omega) A}.$$
  So,
  $$\lambda_k(\Omega) \geqslant \frac{\sqrt{k} -1}{18} \left( \frac{\delta^2_0(\Omega) h_N^2(\Omega)}{ C_1 D(\Omega) \left(1 + \delta^2_0(\Omega) h_N^2(\Omega) \right)} \right)^2.$$
\end{proof}

\section*{Acknowledgements}
The work was supported by the Theoretical Physics and Mathematics
Advancement Foundation «BASIS» Stipend (Student) 25-8-2-18-1.

The author would like to thank A. V. Penskoi for attracting attention to this problem and valuable discussions.

\bibliographystyle{alpha}
\bibliography{bibl.bib}

\end{document}